\documentclass[11pt,a4paper]{article}
\usepackage[T1]{fontenc}
\usepackage{lmodern}
\usepackage[margin=29mm]{geometry}
\usepackage{amsmath,amssymb,amsthm}
\usepackage[hidelinks,pdfencoding=auto]{hyperref}
\hypersetup{pdfauthor={Kun Feng},pdftitle={A sharp bound on limit cycles of odd septic Lienard systems}}
\newcommand{\eps}{\varepsilon}
\newcommand{\dd}{\mathrm d}
\newcommand{\RR}{\mathbb R}
\newcommand{\Sch}{\mathcal S}
\newcommand{\HH}{\mathcal H}
\DeclareMathOperator{\sgn}{sgn}
\newcommand{\lead}[1]{\par\smallskip\noindent\textit{#1}\enspace}
\newcommand{\doi}[1]{\href{https://doi.org/#1}{doi:\allowbreak #1}}
\newtheorem{thm}{Theorem}
\newtheorem{lem}[thm]{Lemma}
\newtheorem{prop}[thm]{Proposition}
\allowdisplaybreaks[1]
\newcommand{\OAI}{\href{https://github.com/openai/math/blob/0a7d702ba75db81ba09de7600adeefcd637588c1/preprints/two-limit-cycles-for-quintic-lienard-systems-September-24-2026/two-limit-cycles-for-quintic-lienard-systems-September-24-2026.pdf}{GitHub}}
\title{\bfseries A sharp bound on limit cycles of odd septic Li\'enard systems}
\author{Kun Feng\\[4pt]
\small Beijing University of Chemical Technology\\[-1pt]
\small\href{mailto:kunfengphd@gmail.com}{\texttt{kunfengphd@gmail.com}}}
\date{Version 2.5 \quad 13 December 2026}

\begin{document}
\maketitle
\begin{abstract}
We prove that a classical Li\'enard system with linear restoring force and an odd septic primitive of the damping term has at most three limit cycles in the plane, counted with multiplicity. If the leading coefficient is positive and the linear coefficient is nonnegative, the bound drops to two. Both bounds are sharp at every prescribed positive damping strength. We compare the squared distances of the two endpoints of a half-orbit from the value of the primitive at a fixed base height. In the main case of three turning points, a difference of Schwarzian derivatives yields a positive integrating factor for which the derivative of a logarithmic ratio becomes strictly increasing beyond a specified height. A strong-damping example shows that the Schwarzian difference can be negative away from a stationary point.
 Three examples illustrate how coexisting cycles can affect the interpretation of rotor vibration.
\end{abstract}


\section{Introduction}
Lins, de Melo and Pugh \cite{LMP} conjectured the bound
$\lfloor(n-1)/2\rfloor$ on the number of limit cycles of a classical
Li\'enard system whose damping term has a polynomial primitive of degree $n$.
In degree seven, general polynomials can produce at least four cycles
\cite{DPR} and even five \cite{MD}. These examples leave open a distinct
question emphasized by Gasull \cite[p.~1347]{Gasull}. Does the proposed
bound hold when the primitive is odd? Rychkov \cite{Rychkov} proved the
odd quintic case. In this paper we treat odd primitives of degree seven.

Consider the system
\begin{equation}\label{eq:ode}
 \dot x=y-\eps F(x),\qquad \dot y=-x,\qquad
 F(x)=x^7+a x^5+b x^3+c x .
\end{equation}
Thus $\ddot x+\eps F'(x)\dot x+x=0$. We count each isolated periodic orbit with the order of the corresponding zero of the displacement on a transverse section.

\begin{thm}\label{th:main}
For all $a,b,c\in\RR$ and $\eps>0$, system \eqref{eq:ode} has at most three limit cycles in the plane, counted with multiplicity. For $c\ge0$ the bound improves to two. For every prescribed $\eps>0$, both bounds are attained by suitable coefficients with simple cycles.
\end{thm}

For a positive leading coefficient the normalization in \eqref{eq:ode} simply factors that coefficient out of the primitive. A negative leading coefficient reduces to the same case by reversing time and replacing $y$ by $-y$. This changes the return map to its inverse up to conjugacy and preserves the order of its displacement at a fixed point.

The lower bound for odd polynomials is classical \cite{survey,Gasull}. Our construction in Section~5 also realizes three simple zeros of a midpoint function at any prescribed base height. The main question is the global upper bound, including degenerate cycles. A perturbative estimate near zero damping alone cannot give this conclusion for a fixed polynomial and arbitrary strength.

The quintic result of OpenAI \cite{OAI} counts geometrically distinct cycles for arbitrary primitives of degree at most five. Its proof uses a quadratic fit to the endpoints of an arc and a Schwarzian derivative of a model correspondence. Cao, Chen and Tang \cite{CCT} developed related criteria for one or two cycles. Here we use the arc coordinates of \cite{OAI} and take Schwarzian derivatives of the two actual squared endpoint distances, both parametrized by the maximum of $x^2/2$ along the arc. Odd symmetry makes it enough to compare the two endpoints of a single arc.

The central step is Proposition~\ref{prop:min}. We express the derivative of an endpoint displacement through a logarithmic ratio $L$. Comparison at equal values of the primitive fixes the sign of $L$ on an initial interval. In the only case that requires a three-cycle bound, we show that any stationary point of $L$ beyond the middle turn is a nondegenerate minimum. Section~5 then counts zeros by Rolle's theorem. Section~\ref{sec:fit} relates the argument to quadratic fitting and is independent of the proof of the upper bound. Section~\ref{sec:apps} gives three numerical examples for a rotor mode. Appendix~\ref{app:limit} explains why the Schwarzian difference itself need not be positive beyond the minimum of the profile derivative.

\section{Arcs at a fixed base height}
On $x>0$ the coordinate $y$ is strictly decreasing in physical time. Put $u=x^2/2$ and write
\begin{equation}\label{eq:arc}
 u_y=\phi(u)-y,\qquad
 \phi(h)=\eps F(\sqrt{2h}),\qquad k(h)=\phi'(h).
\end{equation}
Throughout the proof $t$ is the peak height. Start the solution $u(y,t)$ at $u(\phi(t),t)=t>0$. At a lower height $0<h<t$ denote its two inverse branches by $y_-(h,t)<\phi(h)<y_+(h,t)$ and set
\[
 A=y_+-\phi(h),\; B=\phi(h)-y_-,\quad
 U=A_t,\quad V=B_t,\quad r=(A+B)/2,\quad M=(A-B)/2.
\]
At $h=0$ use one-sided limits. Fix a base $\ell\ge0$. We include a peak $t>\ell$ in $\mathcal T_\ell$ if both endpoint distances at $\ell$ are strictly positive. This qualification matters when $\ell=0$.

\begin{lem}\label{lem:arc}
The set $\mathcal T_\ell$ is an open interval, possibly empty. On it the endpoint distances at $\ell$ are smooth in $t$ and $U,V>0$. For $\ell<h<t$ one has
\begin{equation}\label{eq:h}
 A_h=-1/A-k,\qquad B_h=-1/B+k,\qquad
 U_h=U/A^2,\qquad V_h=V/B^2 .
\end{equation}
\end{lem}

\begin{proof}
At every critical point in $u>0$, $u_{yy}=-1$. Both branches therefore descend strictly from the peak until each positive lower level is reached. They cannot stay above that level indefinitely, since $\phi$ is bounded on $[0,t]$ and the term $-y$ dominates for large $|y|$. The same bound gives finite endpoint limits at zero. Inversion gives \eqref{eq:h}.

Starting in the coordinate $y-\phi(t)$ gives a smooth initial value problem on $u>0$. Return to fixed $y$ and put $\xi=u_t$. Then $\xi_y=k(u)\xi$ and $\xi(\phi(t),t)=1$ since $u_y=0$ at the peak. Implicit differentiation at positive heights gives
\begin{equation}\label{eq:xi}
 \xi(y_+,t)=AU,\qquad \xi(y_-,t)=BV .
\end{equation}
In particular $U,V>0$. Near the peak,
\[
 A,B=\sqrt{2(t-h)}+O(t-h),\qquad
 U,V=\frac1{\sqrt{2(t-h)}}+O(1).
\]
Each expansion holds for both quantities on its left. Indeed, with $w=y-\phi(t)$ one has $u=t-w^2/2+O(w^3)$ and $\xi=1+O(|w|)$. The estimates are locally uniform for $t>0$.

The ordering of both distances in $t$ persists weakly in the limit $h\downarrow0$. Hence the transverse set is upward closed among $t>\ell$. At a transverse endpoint use $y_h=1/(\phi(h)-y)$ on a short final interval. Its denominator stays away from zero and the right side is continuous in $h$ with uniformly bounded derivatives in $y$ of every fixed order on a small neighborhood. Smooth dependence on the initial value yields openness and smooth extension of the $t$ derivatives. The derivative of this scalar flow with respect to its initial value is strictly positive. Thus strict positivity of $U,V$ persists. We require no higher smoothness in $h$ at zero.
\end{proof}

Henceforth, for a fixed base $\ell$ all comparisons use $t\in\mathcal T_\ell$ and $\ell\le h<t$. Introduce
\begin{align}
 D_\ell(t)&=\tfrac12(A^2-B^2)(\ell,t)=2rM,\label{eq:gap}\\
 L(h,t)&=\log\frac{AU}{BV}
 =\int_h^t k(s)\left(\frac1A+\frac1B\right)(s,t)\,\dd s .\label{eq:L}
\end{align}
The integral follows from \eqref{eq:xi} by integrating $(\log\xi)_y=k(u)$ from $y_-$ to $y_+$. Its singularity at zero is integrable since $k(h)=O(h^{-1/2})$ there and the endpoints are transverse. The decisive identity is
\begin{equation}\label{eq:key}
 D_\ell'(t)=(BV)(\ell,t)\bigl(\exp L(\ell,t)-1\bigr).
\end{equation}

\begin{lem}\label{lem:count}
Every zero of $D_\ell$ occurs strictly after the first change of sign of $\phi(h)-\phi(\ell)$ for $h>\ell$. At $\ell=0$, the zeros correspond to the periodic orbits of \eqref{eq:ode}, with orders equal to their return-map multiplicities.
\end{lem}
\begin{proof}
Integrating \eqref{eq:arc} between the two endpoints gives
\[
 D_\ell(t)=\int_{y_-}^{y_+}(\phi(u(y,t))-\phi(\ell))\,\dd y
 =\int_\ell^t k(h)(A+B)(h,t)\,\dd h .
\]
The second equality also follows by differentiating $(A^2-B^2)/2$ in $h$. The integrand in the first expression cannot vanish identically and must take both signs at a zero.

At base zero define the half-return by $R(A(0,t))=B(0,t)$. It is strictly increasing by Lemma~\ref{lem:arc}. On a nonconstant periodic orbit let $s>0$ be the maximum of $|y|$. Since $\dot y=-x$, we have $x=0$ there. After central inversion if necessary, the point is $(0,s)$. As $\dot x=s>0$, the adjacent arcs lie first on the left and then on the right.

Periodicity gives the adjacent axis hits on both sides. Reflect the preceding left arc and call its initial ordinate $u$. Then $R(u)=s$, while $u\le s$ and $R(s)\le s$. Monotonicity gives $s=R(u)\le R(s)\le s$. Thus the right arc has opposite endpoints. Conversely such an arc closes with its central image. Uniqueness identifies the resulting orbit through that section point, with one positive hit per least period.

Near a matched arc, $D_0=(A-B)(A+B)/2$, with $A_t>0$ and $R^{\prime}=V/U>0$. Thus $D_0$ and the half-return displacement have the same order. The left arc is the central reflection of a right arc. Its open segment lies in $x<0$, so the second half-trip gives the first return to the positive $y$-axis. Thus the full return is $R\circ R$, and
\[
 R(R(s))-s=(R(s)-s)\left[1+\int_0^1 R'(s+\theta(R(s)-s))\,\dd\theta\right].
\]
The factor is positive. In particular this reduction also preserves the order of a multiple zero.
\end{proof}
\section{Comparison at equal values of the profile}
For $j=0,1,2$ put
\[
 C_j(h,t)=U^j/A^{j+1}+V^j/B^{j+1}.
\]
For fixed $t$, if $\ell\le h_1<h_2<t$ and $\phi(h_1)=\phi(h_2)$, then
\begin{equation}\label{eq:pair}
 C_j(h_1,t)<C_j(h_2,t).
\end{equation}
Indeed, the interval between the two inverse branches strictly contracts as $h$ increases. At equal profile values both distances $A,B$ decrease, whereas $U,V$ increase by \eqref{eq:h}. Thus in $\int k C_j\,\dd h$ a decreasing piece of $\phi$ followed by an increasing piece over the same values gives a strictly positive net contribution. To see this, substitute $z=\phi(h)$ on each piece and subtract the two values of $C_j$. The sign reverses for an increase followed by a decrease. All uses of $C_1,C_2$ below stop strictly below $t$. For $C_0$ the peak singularity is integrable.

Suppose $d$ is a zero of $k$ with $\ell<d<t$. Integration by parts on $[d,t]$, using $C_0=-(A+B)_h$, gives
\begin{align}
 L(\ell,t)&=\int_\ell^d k C_0\,\dd h+\int_d^t k'(A+B)\,\dd h,\notag\\
 L_t(\ell,t)&=-\int_\ell^d k C_1\,\dd h+\int_d^t k'(U+V)\,\dd h .\label{eq:lt}
\end{align}
On $[\ell,d]$ the differentiated integrand is locally bounded by a constant times $|k|$, since $d<t$ and both endpoints are transverse. In the second integral the peak contributes no boundary term. More explicitly, write $(A+B)(h,t)=\int_h^t(U+V)(h,s)\,\dd s$ and interchange the integrals. The locally uniform inverse square-root bound in Lemma~\ref{lem:arc} justifies this step and continuity of the resulting derivative.

\lead{The possible signs of $k$.}
With $z=2h$, one has
\begin{equation}\label{eq:pol}
 k(h)=\eps\,\frac{P(z)}{\sqrt z},\qquad P(z)=7z^3+5az^2+3bz+c,\qquad
 k''(h)=3\eps\,\frac{35z^3+5az^2-bz+c}{z^{5/2}} .
\end{equation}
Read the signs on $(\ell,\infty)$, ignoring zeros at which the sign is unchanged. The list is $+$, $-+$, $+-+$ or $-+-+$. Let $\mathcal I$ be the part of $\mathcal T_\ell$ strictly beyond the first sign change of $\phi-\phi(\ell)$, or the empty set if no change occurs. By Lemma~\ref{lem:count} only $\mathcal I$ matters.

\lead{At most one change.}
For $+$ there is no zero of $D_\ell$. For $-+$, every $t\in\mathcal I$ satisfies $\phi(t)>\phi(\ell)$. The descending part is paired with part of the ascent, with a further positive contribution from the remaining ascent. Hence $L(\ell,t)>0$ by \eqref{eq:pair}, and $D_\ell$ has at most one zero, necessarily simple.

\lead{Two changes.}
For $+-+$ denote the last turning height by $d$. We may assume $\phi(d)<\phi(\ell)$, as otherwise $\mathcal I$ is empty. Up to and including $d$ we have $L(\ell,t)<0$ on $\mathcal I$ by pairing the rise with the subsequent fall. For $t>d$ the same argument gives $\int_\ell^d k C_1\,\dd h<0$. Also $k'(h)>0$ for $h>d$. Indeed $P$ has two distinct positive roots and all three roots $z_i$ are real, with the largest equal to $2d$. For $z>2d$,
\[
 \frac{\dd}{\dd z}\log\frac{P(z)}{\sqrt z}=
 \sum_{i=1}^3\frac1{z-z_i}-\frac1{2z}>0 .
\]
Equation~\eqref{eq:lt} now gives $L_t(\ell,t)>0$. Thus $L$ has at most one zero on $\mathcal I$, and that zero is simple.

\lead{Three changes.}
Write the three turning heights as $d_1<d<e$. First suppose $\phi(d)\le\phi(\ell)$. For $t\in\mathcal I$ the final ascent ends above $\phi(\ell)$. For almost every level below $\phi(\ell)$ met on $[\ell,t]$, the crossings occur in successive down-up pairs. Above $\phi(\ell)$ there is just the final ascent. Hence $L>0$ by \eqref{eq:pair}.

We are left with
\begin{equation}\label{eq:maincase}
 \ell<d_1<d<e,\qquad \phi(d)>\phi(\ell),\qquad
 \sgn k=(-,+,-,+).
\end{equation}
On $\mathcal I$ up to and including $d$, pairing gives $L>0$. For $t>d$ it gives
\begin{equation}\label{eq:positive}
 \int_\ell^d k C_j\,\dd h>0\qquad (j=1,2).
\end{equation}
The three positive roots of $P$ imply $a<0,b>0,c<0$. By Descartes' rule, $k''$ in \eqref{eq:pol} changes sign exactly once, from negative to positive. Since $k'(d)<0<k'(e)$, there is a unique zero $m$ of $k'$ on $[d,\infty)$. In particular
\begin{equation}\label{eq:turn}
 d<m<e,\qquad k'<0\ \text{on }[d,m),\quad k'>0\ \text{on }(m,\infty),\quad
 k''>0\ \text{on }[m,\infty).
\end{equation}
For $d<t\le m$, \eqref{eq:lt} gives $L_t<0$. To control the remaining peaks we compare two Schwarzian derivatives.
\section{A stationary point of the logarithmic ratio}
\begin{prop}\label{prop:min}
Assume \eqref{eq:maincase}. On $\mathcal T_\ell\cap(d,\infty)$,
\[
                  L_t(\ell,t)=0\quad\Longrightarrow\quad L_{tt}(\ell,t)>0.
\]
\end{prop}

\subsection{Two formulas for the Schwarzian difference}
For $f_t>0$, put $\Sch_t f=\partial_t(f_{tt}/f_t)-\tfrac12(f_{tt}/f_t)^2$. Define
\[
 X_+=A^2/2,\qquad X_-=B^2/2,\qquad
 Z=\Sch_t X_+-\Sch_t X_-,\qquad J=AU^2+BV^2 .
\]
Put $b_\pm=\partial_t\log X_{\pm,t}$. Then $L_t=b_+-b_-$, and factoring $b_+^2-b_-^2$ gives
\begin{equation}\label{eq:Z}
 Z=L_{tt}-\tfrac12 L_t\,\partial_t\log(X_{+,t}X_{-,t}).
\end{equation}
\begin{lem}\label{lem:S}
Assume \eqref{eq:maincase}. For $t>d$ in $\mathcal T_\ell$,
\begin{align}
 Z(\ell,t)&=Z(d,t)+3\int_\ell^d k C_2\,\dd h >Z(d,t),\label{eq:low}\\
 Z(d,t)&=k'(d)J(d,t)+\int_d^t k''(h)J(h,t)\,\dd h .\label{eq:high}
\end{align}
\end{lem}
\begin{proof}
If $X_h=f(h,X)$, differentiation of the defining formula gives
\[
 \partial_h(X_{tt}/X_t)=f_{XX}X_t,\qquad
 \partial_h\Sch_t X=f_{XXX}X_t^2 .
\]
Here $(X_\pm)_h=-1\mp k\sqrt{2X_\pm}$. The two third derivatives in $X$ are $-3k/A^5$ and $3k/B^5$. Thus $Z_h=-3k C_2$. Integration yields the equality in \eqref{eq:low}. Its strict inequality uses \eqref{eq:positive}. For $\ell=0$, use the continuous extensions of the first three $t$ derivatives from Lemma~\ref{lem:arc} and integrability of $k$.

For \eqref{eq:high}, work on the smooth part $u\ge d>0$. Now differentiate $u(y,t)$ at fixed $y$ and set $n=u_{tt}/\xi$, $S=\Sch_t u$. The same flow identity, this time in $y$, gives
\[
 n_y=k'(u)\xi,\qquad S_y=k''(u)\xi^2 .
\]
The endpoints move with $t$. In particular, at any fixed height $h>0$,
\[
 \partial_t\log X_{+,t}=n(y_+,t)+k(h)U,\qquad
 \partial_t\log X_{-,t}=n(y_-,t)-k(h)V .
\]
At $h=d$ the terms with $k(d)$ vanish identically in $t$. The endpoint motion still enters through $n$. Indeed,
\[
 \frac{\dd}{\dd t}n(y_\pm(d,t),t)
 = n_t(y_\pm,t)+k'(d)\xi(y_\pm,t)y_{\pm,t},\qquad (y_{+,t},y_{-,t})=(U,-V).
\]
Subtracting $b_\pm^2/2$ gives
\[
 \Sch_t X_+=S(y_+,t)+k'(d)AU^2,\qquad
 \Sch_t X_-=S(y_-,t)-k'(d)BV^2 .
\]
Subtract and integrate $S_y$. Along the lower branch $\dd y=\dd h/B$ and along the upper one $\dd y=-\dd h/A$. By \eqref{eq:xi},
\[
 S(y_+,t)-S(y_-,t)=\int_d^t k''(h)(BV^2+AU^2)\,\dd h .
\]
This proves \eqref{eq:high}. In particular $J=O((t-h)^{-1/2})$ at the peak. In contrast, $C_2$ grows as a constant times $(t-h)^{-5/2}$, so its integral in \eqref{eq:low} must stop below the peak. The argument avoids differentiating a singular integral twice.
\end{proof}

\subsection{An estimate across the minimum of the profile derivative}
\begin{proof}[Proof of Proposition~\ref{prop:min}]
By \eqref{eq:lt}, \eqref{eq:positive} and \eqref{eq:turn} we have $L_t<0$ for $d<t\le m$. Fix any transverse $t>m$. Write $H_j=\int_\ell^d kC_j\,\dd h$ for $j=1,2$. On $[d,e]$ set $q=-k$ and put $p=q(m)>0$, $v=V(m,t)>0$. Suppress $t$ in the integrands and define
\[
 I=\int_d^m q'V\,\dd h,\qquad K=\int_m^t k'(U+V)\,\dd h,\qquad
 T=\int_m^t k''J\,\dd h .
\]
Splitting \eqref{eq:lt} at $m$ and using \eqref{eq:positive} yields
\begin{equation}\label{eq:KI}
 K-I-L_t(\ell,t)=H_1+\int_d^m q'U\,\dd h>0.
\end{equation}
In particular, $K>I>0$ at a stationary point.

\lead{The interval $[d,m]$.}
In \eqref{eq:high}, integrating by parts up to $m$ cancels the boundary term at $d$ because $k'(m)=0$. Equation \eqref{eq:h} then gives
\begin{align*}
 Z(d,t)&=T+\int_d^m q'J_h\,\dd h,\\
 J_h&=(1/A+q)U^2+(1/B-q)V^2>-qV^2.
\end{align*}
Write $I_h^*=\int_d^h q'(x)V(x)\,\dd x$. Integrating $(qV)'$ from $h$ to $m$ gives
\[
 pv-I+I_h^*-q(h)V(h)=\int_h^m \frac{q(x)V(x)}{B(x)^2}\,\dd x\ge0 .
\]
Since $q'\ge0$, we obtain
\[
 \int_d^m q'qV^2\,\dd h\le\int_d^m(pv-I+I_h^*)q'V\,\dd h
 =pvI-\tfrac12 I^2 .
\]
As $q'>0$ on $(d,m)$, the strict pointwise estimate for $J_h$ gives
\begin{equation}\label{eq:cost}
 Z(d,t)>T-pvI+\tfrac12 I^2 .
\end{equation}

\lead{The interval beyond $m$.}
Set $s=\min(t,e)$ and $\delta=q(s)\ge0$. Work only on $m<h<s$, where $q\ge\delta$. By \eqref{eq:h}, $(AU)_h=qU$ and $(BV)_h=-qV$. Hence
\[
 (BV)(h)=(BV)(s)+\int_h^s qV,\qquad
 (BV)(s)>\delta\int_h^s U .
\]
Indeed, if $s=t$, both products have limit one at the peak and $1-\int_h^t qU=(AU)(h)>0$. This includes $t=e$. If $s=e<t$, then $(BV)(e)>0$ and $\delta=0$. Since $V\ge v$,
\begin{equation}\label{eq:bridge}
 J(h)>v(BV)(h)>v\delta\int_h^s(U+V)+v^2\int_h^s(q-\delta).
\end{equation}
Multiply by $k''(h)>0$ and integrate on $(m,s)$. The omitted part of $T$ is nonnegative. All integrals converge by the inverse square-root bound. Reversing order on $m<h<x<s$ gives the weight $\int_m^x k''=k'(x)$. Either $s=t$ or $\delta=0$, so $\delta\int_m^s k'(U+V)=\delta K$. Thus
\[
 T>v\delta K+v^2\int_m^s k'(q-\delta)\,\dd h
   =v\delta K+\tfrac12 v^2(p-\delta)^2 .
\]
Substituting in \eqref{eq:cost} and completing the square yields
\begin{equation}\label{eq:square}
 Z(d,t)>v\delta(K-I)+\tfrac12[I-v(p-\delta)]^2 .
\end{equation}
Combining \eqref{eq:low}, \eqref{eq:KI} and \eqref{eq:square}, for every transverse $t>m$ we find
\[
 Z(\ell,t)-v\delta L_t(\ell,t)>
 3H_2+v\delta\left(H_1+\int_d^m q'U\,\dd h\right)
 +\tfrac12[I-v(p-\delta)]^2>0 .
\]
At a stationary point the left side equals $L_{tt}(\ell,t)$ by \eqref{eq:Z}, proving the proposition.
\end{proof}

\lead{A monotonicity consequence.}
Retain assumption \eqref{eq:maincase}. If $\mathcal T_\ell\cap(m,\infty)$ is nonempty, fix $t_0$ there. On this interval put $v(\tau)=V(m,\tau)$ and $\delta(\tau)=q(\min(\tau,e))$. Define
\[
 W(t)=\frac{\exp\!\left[-\int_{t_0}^t v(\tau)\delta(\tau)\,\dd\tau\right]}
 {\sqrt{X_{+,t}(\ell,t)X_{-,t}(\ell,t)}}.
\]
Then $(W L_t)'=W(Z-v\delta L_t)>0$ by \eqref{eq:Z}. Only continuity of $\delta$ is used at $e$. This gives a strictly increasing weighted derivative without requiring convexity of $L$.
\section{Counting zeros and attaining the bounds}
\begin{thm}\label{th:all}
For every fixed $\ell\ge0$, the function $M(\ell,r)$ on the interval of transverse half-widths has at most three zeros counted with multiplicity. If $k$ changes sign at most twice on $(\ell,\infty)$, there are at most two zeros counted with multiplicity. For every $\ell\ge0$ and every fixed $\eps>0$, there are coefficients giving three simple zeros.
\end{thm}

\begin{proof}[Proof of the upper bounds in Theorems~\ref{th:main} and~\ref{th:all}]
The parameter change $t\mapsto r$ is regular because $r_t=(U+V)/2>0$. Hence $D_\ell=2rM$ preserves the orders of the zeros of $M$. In case \eqref{eq:maincase}, Proposition~\ref{prop:min} shows that each zero of $L_t$ beyond $d$ crosses strictly from negative to positive. There can be at most one such crossing. Indeed, $L_t<0$ for $d<t\le m$ and $WL_t$ is strictly increasing thereafter. Thus $L$ there is strictly monotone or decreases and then increases, with a nondegenerate minimum. It has at most two zeros counted with multiplicity. There are no additional zeros of $L$ in $\mathcal I$ up to $d$. In the other cases Section 3 gives at most one simple zero of $L$ on $\mathcal I$.

Equation~\eqref{eq:key} preserves the orders from $L$ to $D_\ell'$. Rolle's theorem, including the loss of one order at each multiple zero, bounds the total multiplicity of the zeros of $D_\ell$ by one more than that of $D_\ell'$ on $\mathcal I$. This argument applies to every finite selection of zeros and rules out flat zeros as well. Lemma~\ref{lem:count} finishes the count. At $\ell=0$ the three-change case requires $c<0$.
\end{proof}

\begin{proof}[Proof of sharpness]
Fix $\eps>0$ and $\ell\ge0$. Put $\sigma=1/2$ if $\ell=0$ and $\sigma=0$ otherwise. Define
\[
 \beta_j=\int_0^1 w^{j-\sigma}(1-w)^{1/2}\,\dd w,\quad
 \Pi(s)=\sum_{j=0}^3 p_js^j=(s-1)(s-2)(s-3),\quad
 Q(w)=\sum_{j=0}^3\frac{\beta_3}{\beta_j}p_jw^j .
\]
For $\rho>0$ small choose $a,b,c$ by
\begin{equation}\label{eq:sharp}
                 P(2h)=56\rho^3 Q((h-\ell)/\rho).
\end{equation}
This is possible because the coefficient of $h^3$ is $56$ on either side. In particular for $\ell=0$ this gives
\[
 a=-\tfrac{21}2\rho,\qquad b=\tfrac{385}{12}\rho^2,\qquad c=-\tfrac{105}4\rho^3 .
\]
Write $t=\ell+\rho s$, $1/2\le s\le7/2$, and $A_0(h)=\sqrt{2(t-h)}$. The difference $A-A_0$ satisfies $(A-A_0)_h=(A-A_0)/(AA_0)-k$ and tends to zero at the peak. Backward integration gives
\[
 \max\{|A-A_0|,|B-A_0|\}\le\int_h^t |k(z)|\,\dd z=O(\rho^{4-\sigma}).
\]
First stop at $t-\eta$ and let $\eta\downarrow0$. The backward integrating factor has modulus at most one, so the terminal difference disappears. Pass to the base by continuity. Since $A_0(\ell)\ge\sqrt\rho$, these peaks are transverse. Replacing $A+B$ by $2A_0$ in the integral for $D_\ell$ costs at most $2(\int_\ell^t|k|)^2$. In the integral for $D_\ell$ substitute $h=\ell+\rho w$ and divide by $112\eps\rho^{9/2-\sigma}$, with the divisor further multiplied by $\ell^{-1/2}$ when $\ell>0$. The result converges uniformly to
\[
             \int_0^s Q(w) w^{-\sigma}\sqrt{s-w}\,\dd w
                =\beta_3 s^{3/2-\sigma}\Pi(s).
\]
The limiting signs alternate at $s=1/2,3/2,5/2,7/2$. The three zeros so obtained are simple by the multiplicity bound. For the two-cycle bound at $\ell=0$, use $\Pi(s)=(s+1)(s-1)(s-2)$ instead. This gives $c>0$ and the signs alternate at the first three test points.
\end{proof}

\subsection{Attainment by a corrected energy}
For Theorem~\ref{th:main} we need only $\ell=0$. We give a second construction, used in the Lean proof. Fix the shape coefficients and let the strength $\delta>0$ tend to zero. Write $s=x^2+y^2$ and $\mathcal L=y\partial_x-x\partial_y$.
Starting with $H_0=0$, define for $1\le j\le4$
\[
 H_j=\frac{(2j-1)sH_{j-1}-x^{2j-1}y}{2j},\qquad H=H_4+aH_3+bH_2+cH_1 .
\]
Since $\mathcal Ls=0$, induction gives $\mathcal LH_j=x^{2j}-\binom{2j}{j}s^j/4^j$. Thus $\mathcal LH=xF(x)-P_*(s)$, where
\[
 P_*(s)=\frac{35}{128}s^4+\frac{5a}{16}s^3+\frac{3b}{8}s^2+\frac c2 s .
\]
The corrected energy $W=s/2+\delta H$ equals $y^2/2$ on the axis $x=0$. Along solutions we have
\[
 \dot W=-\delta P_*(s)-\delta^2 F(x)\partial_x H(x,y).
\]
Fix a peak height $t>0$. At $\delta=0$ the right arc through the peak is the right semicircle $s=2t$, with two transverse crossings. Continuous dependence and transversality give a right arc for all sufficiently small $\delta$, with $s=2t+o(1)$ uniformly along the arc.
If $P_*(2t)\ne0$, then $P_*$ is bounded away from zero on a fixed compact annulus, where the coefficient of the remainder is bounded. Hence $\dot W$ has sign opposite to $P_*(2t)$ throughout the arc. The initial energy minus the final energy is $D_0$, so $D_0$ has the sign of $P_*(2t)$.
The two choices of coefficients give the following factorizations.
\[
\begin{array}{c@{\qquad}l}
 (a,b,c)&128P_*(s)/35\\[2pt]
 (-21/4,385/48,-105/32)&s(s-1)(s-2)(s-3)\\
 (-7/4,-35/48,35/32)&s(s+1)(s-1)(s-2).
\end{array}
\]
Test the first row at $t=1/4,3/4,5/4,7/4$ and the second at the first three heights. Opposite signs at adjacent test points give at least three and two distinct periodic orbits, respectively.
For a prescribed $\eps>0$, put $q=(\delta/\eps)^{1/6}$. Multiplying both phase coordinates by $q$ gives strength $\eps$ and coefficients $(q^2a,q^4b,q^6c)$. This dilation preserves the orbit count and the sign of $c$. The multiplicity bounds force all the resulting cycles to be simple.

\section{Quadratic fitting and the range of the sign estimate}\label{sec:fit}
For this interpretation only, use the quadratic fit of \cite[Theorem 3.6]{OAI}. Here $v$ denotes a width derivative, distinct from $V(m,t)$ in Section 4. At fixed $\ell$ let $\HH(\lambda,\kappa,r)$ be the relative midpoint of the model profile $\lambda(u-\ell)+\kappa(u-\ell)^2/2$. Fit $\HH=M$ and $\HH_r=M_r=v$. These data are interior since $|M|<r$ and $|v|=|U-V|/(U+V)<1$. The cited theorem gives a smooth fit with
\[
 P_*=\HH_\lambda>0,\qquad G_*=\HH_\lambda\HH_{r\kappa}-\HH_\kappa\HH_{r\lambda}>0.
\]
The subscript $r$ on $\HH$ holds the model parameters fixed. Differentiating the fit at fixed base gives $P_*\lambda_r+\HH_\kappa\kappa_r=0$, and hence
\[
 M_{rr}=\HH_{rr}+\frac{G_*}{P_*}\kappa_r,\qquad
 L=2\left(\operatorname{arctanh}(M/r)+\operatorname{arctanh}v\right).
\]
In the second formula we used $A=r+M$, $B=r-M$ and $U/V=(1+v)/(1-v)$. Consequently
\begin{equation}\label{eq:fit}
 \frac{\dd L}{\dd r}=\frac{2G_*}{P_*(1-v^2)}(\kappa_r-\Gamma),\qquad
 \Gamma=-\frac{P_*}{G_*}
 \left[\HH_{rr}+(1-v^2)\frac{rv-M}{r^2-M^2}\right].
\end{equation}
In case \eqref{eq:maincase}, on the interval corresponding to $t>d$, the difference $\kappa_r-\Gamma$ has at most one zero, necessarily simple and from negative to positive. Indeed $r_t>0$ and at a stationary point $\dd^2 L/\dd r^2=L_{tt}/r_t^2>0$. For the two-change case with $\phi(d)<\phi(\ell)$, the difference is positive beyond the last turn $d$. For $t\le d$ the comparison in Section 3 controls the sign of $L$ on $\mathcal I$ only.

\lead{Why the restriction $t>d$ matters.}
Take $\ell=0$. At fixed $r>0$ the first variation of $D_0=2rM$ at $\eps=0$ is $\int_{-r}^r F(\sqrt{r^2-y^2})\,\dd y$ since the unperturbed arc is $u=(r^2-y^2)/2$. Thus
\[
 M=\frac{\pi\eps}{256}(64cr+48br^3+40ar^5+35r^7)+O(\eps^2).
\]
The endpoint argument in Lemma~\ref{lem:arc} applies with $\eps$ as a parameter. Since $r_t>0$, the expansion holds with any fixed number of width derivatives locally. Locally $r(t,\eps)=\sqrt{2t}+O(\eps)$ together with its $t$ derivatives. Using the two inverse hyperbolic tangents above, we obtain, with $z=2t$,
\[
 L_t(0,t)=\frac{3\pi\eps}{8}(8b+20az+35z^2)+O(\eps^2).
\]
For a concrete example take $a=-21/2$, $b=385/12$ and $c=-105/4$. The signs of $P$ at $0,1,2,5/2,5$ are $-,+,+,-,+$, and $\phi(3/4)>0$ since $F(\sqrt{3/2})/\sqrt{3/2}=13/8$. Thus \eqref{eq:maincase} holds and $1<d<5/4$. The peaks with $z=3/2,2,5$ all lie in $\mathcal I$ for small positive $\eps$. The quadratic in parentheses has respective values $245/12,-70/3,245/3$. By \eqref{eq:fit}, $\kappa_r-\Gamma$ therefore changes sign at least twice on $\mathcal I$ in width coordinates. Also,
\[
 L_{tt}(0,5/4)=-105\pi\eps/4+O(\eps^2)<0 .
\]
This peak lies beyond $d$ and has $L_t<0$. Proposition~\ref{prop:min} thus cannot be replaced by convexity on that interval.

\lead{The unshifted derivative can change sign at least twice.}
Still at $\ell=0$, take $a=-1,b=0,c=1/1000$. At the zero model the first variations give
\[
 \HH=\lambda r^2/3+\kappa r^4/15+O((|\lambda|+|\kappa|)^2).
\]
Indeed, the same integral formula applies to $u$ and $u^2/2$. The two displayed powers satisfy $r^2\HH_{rr}=5r\HH_r-8\HH$ to first order, and the fitted parameters are $O(\eps)$. It follows, with $s=r^2$, that
\[
 r\frac{G_*}{P_*}\kappa_r
     =\frac{\pi\eps}{256}\left(192c-120s^2+525s^3\right)+O(\eps^2).
\]
The signs at $s=1/100,1/10,1$ are $+,-,+$ for every sufficiently small positive $\eps$. All three arcs belong to the same transverse interval. The signs also persist at a sufficiently small positive base height by continuity. Thus a universal one-change assertion for $\kappa_r$ on the full width interval would be false. No upper bound for its unshifted variation in the three-change case is needed for Theorem~\ref{th:main}.

\section{Three rotor vibration examples}\label{sec:apps}
The author, Kun Feng, supplied the engineering context and posed the questions considered here. In a rotor with self-excited vibration \cite{MC}, can one mode sustain two distinct stable amplitudes? Can large oscillations persist after small disturbances begin to decay? We study a single autonomous mode with illustrative parameters. All results in this section come from simulations.

Let $q$ denote modal displacement, $q_0=20\,\mu\mathrm m$, $\omega_0=2\pi(50\,\mathrm{Hz})$ and $N$ the numerical value of shaft speed in rpm. With physical time $s$, consider

\[
 \ddot q+\omega_0^2q+\eps\omega_0 F'(q/q_0)\dot q=0,\qquad
 x=q/q_0,\quad \tau=\omega_0 s,\quad \eps=0.015 .
\]
These substitutions give \eqref{eq:ode} with $y=x'+\eps F(x)$, where a prime on $x$ denotes a $\tau$ derivative. The shaft frequency $N/60$ ranges from $100$ to $133.33$ Hz. The assumed mode is subsynchronous. We freeze $N$ in each calculation and omit unbalance forcing, other modes and contact impacts. Amplitudes are positive peaks measured from equilibrium.

Write $\mathcal P(\rho)$ for the next positive peak of $x$ starting at $(x,x')=(\rho,0)$, and $\Delta=\mathcal P-\mathrm{id}$. At a fixed point of period $T$ in $\tau$, the nontrivial Floquet multiplier is

\[
 \mu=\mathcal P'(\rho)=\exp\left(-\eps\int_0^T F'(x(\tau))\,\dd\tau\right).
\]
Indeed the variational determinant integrates the divergence, and the tangent multiplier is one. For the initial design, integrate the energy loss $-\eps F'(x)(x')^2$ on $x=\rho\cos\tau$. With $z=\rho^2$ this gives

\[
 \Delta(\rho)=-\pi\eps\rho G(z)+O(\eps^2),\qquad
 G(z)=c+\tfrac34 bz+\tfrac58 az^2+\tfrac{35}{64}z^3 .
\]
The expansion holds locally for $\rho>0$ as $\eps\to0$. We locate cycles by integrating the full equation, since a double root of $G$ can shift under the higher order terms.

\begin{figure}[htbp]\centering
\begingroup\setlength{\unitlength}{1pt}\scriptsize
\begin{picture}(378,137)(-20,-20)
\thinlines\put(4,0){\line(1,0){150}}\put(4,0){\line(0,1){94}}
\qbezier(4.00,-2.00)(4.00,-1.00)(4.00,0.00)
\put(4.00,-8.00){\makebox(0,0)[]{0}}
\qbezier(41.50,-2.00)(41.50,-1.00)(41.50,0.00)
\put(41.50,-8.00){\makebox(0,0)[]{12}}
\qbezier(79.00,-2.00)(79.00,-1.00)(79.00,0.00)
\put(79.00,-8.00){\makebox(0,0)[]{24}}
\qbezier(116.50,-2.00)(116.50,-1.00)(116.50,0.00)
\put(116.50,-8.00){\makebox(0,0)[]{36}}
\qbezier(154.00,-2.00)(154.00,-1.00)(154.00,0.00)
\put(154.00,-8.00){\makebox(0,0)[]{48}}
\qbezier(2.00,2.00)(3.00,2.00)(4.00,2.00)
\put(0.00,2.00){\makebox(0,0)[r]{$-3$}}
\qbezier(2.00,32.00)(3.00,32.00)(4.00,32.00)
\put(0.00,32.00){\makebox(0,0)[r]{$0$}}
\qbezier(2.00,62.00)(3.00,62.00)(4.00,62.00)
\put(0.00,62.00){\makebox(0,0)[r]{$3$}}
\qbezier(2.00,92.00)(3.00,92.00)(4.00,92.00)
\put(0.00,92.00){\makebox(0,0)[r]{$6$}}
\thinlines\put(203,0){\line(1,0){150}}\put(203,0){\line(0,1){94}}
\qbezier(203.00,-2.00)(203.00,-1.00)(203.00,0.00)
\put(203.00,-8.00){\makebox(0,0)[]{7000}}
\qbezier(240.50,-2.00)(240.50,-1.00)(240.50,0.00)
\put(240.50,-8.00){\makebox(0,0)[]{7250}}
\qbezier(278.00,-2.00)(278.00,-1.00)(278.00,0.00)
\put(278.00,-8.00){\makebox(0,0)[]{7500}}
\qbezier(315.50,-2.00)(315.50,-1.00)(315.50,0.00)
\put(315.50,-8.00){\makebox(0,0)[]{7750}}
\qbezier(353.00,-2.00)(353.00,-1.00)(353.00,0.00)
\put(353.00,-8.00){\makebox(0,0)[]{8000}}
\qbezier(201.00,3.80)(202.00,3.80)(203.00,3.80)
\put(199.00,3.80){\makebox(0,0)[r]{38.2}}
\qbezier(201.00,22.80)(202.00,22.80)(203.00,22.80)
\put(199.00,22.80){\makebox(0,0)[r]{38.7}}
\qbezier(201.00,41.80)(202.00,41.80)(203.00,41.80)
\put(199.00,41.80){\makebox(0,0)[r]{39.2}}
\qbezier(201.00,60.80)(202.00,60.80)(203.00,60.80)
\put(199.00,60.80){\makebox(0,0)[r]{39.7}}
\qbezier(201.00,79.80)(202.00,79.80)(203.00,79.80)
\put(199.00,79.80){\makebox(0,0)[r]{40.2}}
\put(76.00,-18.00){\makebox(0,0)[]{Peak ($\mu$m)}}
\put(277.00,-18.00){\makebox(0,0)[]{$N$ (rpm)}}
\put(4.00,106.00){\makebox(0,0)[l]{(a) Peak change ($\mu$m)}}
\put(203.00,106.00){\makebox(0,0)[l]{(b) Peak ($\mu$m)}}
\linethickness{0.35pt}
\qbezier(4.00,32.00)(79.00,32.00)(154.00,32.00)
\linethickness{0.85pt}
\qbezier(4.00,32.00)(4.78,32.45)(5.56,32.90)
\qbezier(5.56,32.90)(6.34,33.34)(7.12,33.78)
\qbezier(7.12,33.78)(7.91,34.21)(8.69,34.65)
\qbezier(8.69,34.65)(9.47,35.06)(10.25,35.48)
\qbezier(10.25,35.48)(11.03,35.88)(11.81,36.28)
\qbezier(11.81,36.28)(12.59,36.65)(13.38,37.02)
\qbezier(13.38,37.02)(14.16,37.36)(14.94,37.71)
\qbezier(14.94,37.71)(15.72,38.02)(16.50,38.33)
\qbezier(16.50,38.33)(17.28,38.61)(18.06,38.88)
\qbezier(18.06,38.88)(18.84,39.12)(19.62,39.36)
\qbezier(19.62,39.36)(20.41,39.56)(21.19,39.76)
\qbezier(21.19,39.76)(21.97,39.92)(22.75,40.07)
\qbezier(22.75,40.07)(23.53,40.18)(24.31,40.30)
\qbezier(24.31,40.30)(25.09,40.37)(25.88,40.44)
\qbezier(25.88,40.44)(26.66,40.46)(27.44,40.49)
\qbezier(27.44,40.49)(28.22,40.47)(29.00,40.45)
\qbezier(29.00,40.45)(29.78,40.39)(30.56,40.32)
\qbezier(30.56,40.32)(31.34,40.22)(32.12,40.11)
\qbezier(32.12,40.11)(32.91,39.96)(33.69,39.81)
\qbezier(33.69,39.81)(34.47,39.62)(35.25,39.43)
\qbezier(35.25,39.43)(36.03,39.21)(36.81,38.98)
\qbezier(36.81,38.98)(37.59,38.71)(38.38,38.45)
\qbezier(38.38,38.45)(39.16,38.14)(39.94,37.84)
\qbezier(39.94,37.84)(40.72,37.51)(41.50,37.17)
\qbezier(41.50,37.17)(42.28,36.80)(43.06,36.44)
\qbezier(43.06,36.44)(43.84,36.04)(44.62,35.64)
\qbezier(44.62,35.64)(45.41,35.22)(46.19,34.80)
\qbezier(46.19,34.80)(46.97,34.35)(47.75,33.91)
\qbezier(47.75,33.91)(48.53,33.44)(49.31,32.97)
\qbezier(49.31,32.97)(50.09,32.49)(50.88,32.00)
\qbezier(50.88,32.00)(51.66,31.50)(52.44,31.00)
\qbezier(52.44,31.00)(53.22,30.48)(54.00,29.97)
\qbezier(54.00,29.97)(54.78,29.45)(55.56,28.92)
\qbezier(55.56,28.92)(56.34,28.39)(57.12,27.87)
\qbezier(57.12,27.87)(57.91,27.33)(58.69,26.80)
\qbezier(58.69,26.80)(59.47,26.27)(60.25,25.74)
\qbezier(60.25,25.74)(61.03,25.21)(61.81,24.69)
\qbezier(61.81,24.69)(62.59,24.17)(63.38,23.65)
\qbezier(63.38,23.65)(64.16,23.15)(64.94,22.64)
\qbezier(64.94,22.64)(65.72,22.15)(66.50,21.66)
\qbezier(66.50,21.66)(67.28,21.20)(68.06,20.73)
\qbezier(68.06,20.73)(68.84,20.29)(69.62,19.85)
\qbezier(69.62,19.85)(70.41,19.44)(71.19,19.03)
\qbezier(71.19,19.03)(71.97,18.66)(72.75,18.29)
\qbezier(72.75,18.29)(73.53,17.97)(74.31,17.64)
\qbezier(74.31,17.64)(75.09,17.36)(75.88,17.09)
\qbezier(75.88,17.09)(76.66,16.87)(77.44,16.65)
\qbezier(77.44,16.65)(78.22,16.50)(79.00,16.35)
\qbezier(79.00,16.35)(79.78,16.27)(80.56,16.19)
\qbezier(80.56,16.19)(81.34,16.20)(82.12,16.21)
\qbezier(82.12,16.21)(82.91,16.31)(83.69,16.42)
\qbezier(83.69,16.42)(84.47,16.63)(85.25,16.85)
\qbezier(85.25,16.85)(86.03,17.18)(86.81,17.52)
\qbezier(86.81,17.52)(87.59,17.99)(88.38,18.46)
\qbezier(88.38,18.46)(89.16,19.09)(89.94,19.71)
\qbezier(89.94,19.71)(90.72,20.51)(91.50,21.31)
\qbezier(91.50,21.31)(92.28,22.30)(93.06,23.30)
\qbezier(93.06,23.30)(93.84,24.50)(94.62,25.71)
\qbezier(94.62,25.71)(95.41,27.15)(96.19,28.59)
\qbezier(96.19,28.59)(96.97,30.30)(97.75,32.00)
\qbezier(97.75,32.00)(98.53,33.97)(99.31,35.95)
\qbezier(99.31,35.95)(100.09,38.22)(100.88,40.48)
\qbezier(100.88,40.48)(101.66,43.03)(102.44,45.58)
\qbezier(102.44,45.58)(103.22,48.39)(104.00,51.20)
\qbezier(104.00,51.20)(104.78,54.21)(105.56,57.22)
\qbezier(105.56,57.22)(106.34,60.34)(107.12,63.46)
\qbezier(107.12,63.46)(107.91,66.55)(108.69,69.63)
\qbezier(108.69,69.63)(109.47,72.52)(110.25,75.42)
\qbezier(110.25,75.42)(111.03,77.95)(111.81,80.49)
\qbezier(111.81,80.49)(112.59,82.56)(113.38,84.62)
\qbezier(113.38,84.62)(114.16,86.14)(114.94,87.66)
\qbezier(114.94,87.66)(115.72,88.62)(116.50,89.58)
\qbezier(116.50,89.58)(117.28,90.01)(118.06,90.45)
\qbezier(118.06,90.45)(118.84,90.40)(119.62,90.35)
\qbezier(119.62,90.35)(120.41,89.88)(121.19,89.41)
\qbezier(121.19,89.41)(121.97,88.59)(122.75,87.76)
\qbezier(122.75,87.76)(123.53,86.63)(124.31,85.51)
\qbezier(124.31,85.51)(125.09,84.14)(125.88,82.76)
\qbezier(125.88,82.76)(126.66,81.18)(127.44,79.61)
\qbezier(127.44,79.61)(128.22,77.86)(129.00,76.12)
\qbezier(129.00,76.12)(129.78,74.23)(130.56,72.35)
\qbezier(130.56,72.35)(131.34,70.36)(132.12,68.36)
\qbezier(132.12,68.36)(132.91,66.28)(133.69,64.19)
\qbezier(133.69,64.19)(134.47,62.03)(135.25,59.87)
\qbezier(135.25,59.87)(136.03,57.65)(136.81,55.43)
\qbezier(136.81,55.43)(137.59,53.16)(138.38,50.89)
\qbezier(138.38,50.89)(139.16,48.57)(139.94,46.26)
\qbezier(139.94,46.26)(140.72,43.91)(141.50,41.56)
\qbezier(141.50,41.56)(142.28,39.18)(143.06,36.80)
\qbezier(143.06,36.80)(143.84,34.40)(144.62,32.00)
\qbezier(144.62,32.00)(145.41,29.58)(146.19,27.15)
\qbezier(146.19,27.15)(146.97,24.71)(147.75,22.27)
\qbezier(147.75,22.27)(148.53,19.82)(149.31,17.36)
\qbezier(149.31,17.36)(150.09,14.89)(150.88,12.43)
\qbezier(150.88,12.43)(151.66,9.95)(152.44,7.47)
\qbezier(152.44,7.47)(153.22,4.99)(154.00,2.51)
\put(50.88,32.00){\circle*{3.6}}
\put(97.75,32.00){\circle{3.6}}
\put(144.62,32.00){\circle*{3.6}}
\qbezier[6](353.00,4.09)(345.31,5.33)(337.62,6.58)
\qbezier[9](337.62,6.58)(326.60,8.48)(315.58,10.38)
\qbezier[8](315.58,10.38)(305.49,12.28)(295.40,14.18)
\qbezier[8](295.40,14.18)(286.27,16.08)(277.13,17.98)
\qbezier[7](277.13,17.98)(268.97,19.88)(260.81,21.78)
\qbezier[6](260.81,21.78)(253.65,23.68)(246.49,25.58)
\qbezier[5](246.49,25.58)(240.36,27.48)(234.23,29.38)
\qbezier[4](234.23,29.38)(229.15,31.28)(224.08,33.18)
\qbezier[3](224.08,33.18)(220.08,35.08)(216.09,36.98)
\qbezier[3](216.09,36.98)(213.20,38.88)(210.32,40.78)
\qbezier[2](210.32,40.78)(208.56,42.68)(206.81,44.58)
\qbezier[1](206.81,44.58)(206.22,46.48)(205.63,48.38)
\qbezier(205.63,48.38)(206.23,50.28)(206.83,52.18)
\qbezier(206.83,52.18)(208.65,54.08)(210.46,55.98)
\qbezier(210.46,55.98)(213.53,57.88)(216.59,59.78)
\qbezier(216.59,59.78)(220.93,61.68)(225.27,63.58)
\qbezier(225.27,63.58)(230.91,65.48)(236.55,67.38)
\qbezier(236.55,67.38)(243.52,69.28)(250.49,71.18)
\qbezier(250.49,71.18)(258.83,73.08)(267.16,74.98)
\qbezier(267.16,74.98)(276.89,76.88)(286.62,78.78)
\qbezier(286.62,78.78)(297.77,80.68)(308.92,82.58)
\qbezier(308.92,82.58)(321.52,84.48)(334.12,86.38)
\qbezier(334.12,86.38)(343.56,87.67)(353.00,88.97)
\put(205.63,48.38){\circle*{3.6}}
\put(353.00,88.97){\circle*{3.6}}
\put(353.00,4.09){\circle{3.6}}
\put(213.00,47.00){\makebox(0,0)[l]{$7018$ rpm}}
\put(114.00,6.00){\makebox(0,0)[]{$7000$ rpm}}
\end{picture}
\endgroup
\caption{Peak return in Example~1 and the high-amplitude branches in Example~2. In (a), open and filled circles mark repelling and attracting returns. In (b), the dotted branch repels and the solid branch attracts.}\label{fig:rotor}\end{figure}
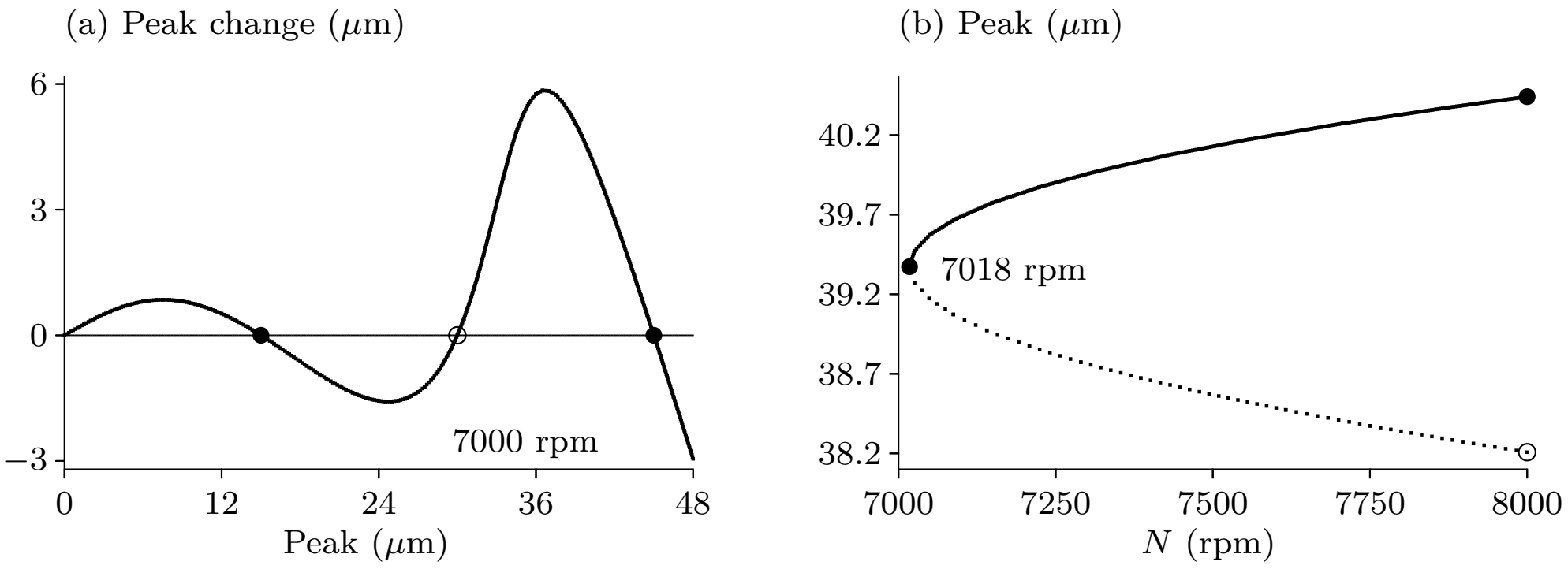

\lead{1. Two attracting amplitudes at 7000 rpm.} Choose $G(z)=(35/64)(z-0.75^2)(z-1.5^2)(z-2.25^2)$. This fixes

\[
 a=-6.890625,\qquad b_0=11.304931640625,\qquad c_0=-3.5039520263671875 .
\]
The returns near $15$ and $45\,\mu\mathrm m$ are attracting. A repelling return near $30\,\mu\mathrm m$ separates them (Table~\ref{tab:rotor}, Figure~\ref{fig:rotor}a). A monitor that records only settled amplitudes could therefore miss the middle cycle. A peak reading has this interpretation only on the chosen section. Instantaneous displacement alone does not determine the basin.

\begin{table}[htbp]\caption{Numerical cycles by example and speed. Peaks and multipliers correspond in order. A multiplier below one indicates attraction.}\label{tab:rotor}
\begin{center}\small
\begin{tabular}{@{}clll@{}}
\hline
 & $N$ (rpm) & Peak ($\mu$m) & $\mu$ \\ \hline
1 & 7000 & $15.00,\ 30.00,\ 45.00$ & $0.802,\ 1.735,\ 0.035$ \\
2 & 6000 & $6.69$ & $0.921$ \\
  & 7000 & $7.07$ & $0.913$ \\
  & 8000 & $7.43,\ 38.21,\ 40.44$ & $0.906,\ 1.337,\ 0.693$ \\
3 & 8000 $(c<0)$ & $1.56,\ 35.92,\ 43.10$ & $0.995,\ 2.141,\ 0.204$ \\
  & 8000 $(c>0)$ & $36.15,\ 42.97$ & $2.107,\ 0.224$ \\ \hline
\end{tabular}
\end{center}
\end{table}
\lead{2. A speed-dependent fold.} At $b=b_0$ the cubic is $G(z)=c+(35/64)z(z-3.9375)^2$. Thus its upper double root and its root at zero occur at the same $c$. To separate the two events set $b=b_0+0.35$ and keep $a$ fixed. Write $c_*$ for the value making the larger stationary point of $G$ a root. Set

\[
 c(N)=c_*-\frac{N-7000}{10000},\qquad c_*\simeq-1.02546539 .
\]
Solving $\Delta=\partial_\rho\Delta=0$ numerically gives $c_f\simeq-1.02722017$, or $N_f\simeq7017.55$ rpm, at $39.373\,\mu\mathrm m$. Here $\partial_c\Delta\simeq-0.0931$ and $\partial_{\rho\rho}\Delta\simeq-5.91$. Both signs predict two nearby returns for $N>N_f$. At $8000$ rpm they differ by only $2.23\,\mu\mathrm m$. The low branch persists. Crossing the fold in an increasing speed sweep therefore need not produce a jump from the low branch.

For condition monitoring, a speed-dependent threshold \cite{LMF} and a model fold answer different questions. The former flags a departure from reference data. The latter estimates where a pair of periodic responses can coexist. In this example an error of $0.002$ in the fitted offset of $c(N)$ shifts the inferred fold by $20$ rpm, more than the discrepancy between averaging and shooting.

\lead{3. Assessing a putative surface repair at 8000 rpm.} Set $b=b_0-0.35$. Suppose two fits, before and after a proposed bearing treatment, differ only in $c$, from $-0.05$ to $+0.05$. The origin changes from unstable to asymptotically stable. Yet the large attracting cycle moves only from $43.10$ to $42.97\,\mu\mathrm m$. With $c>0$ a small transient can decay while a large periodic response persists. This is consistent with the two-cycle bound in Theorem~\ref{th:main}.

A separate check for surface damage could use the envelope spectrum of housing acceleration \cite{FLH}. For nine rolling elements, a fixed outer ring, zero contact angle and a rolling-element to pitch diameter ratio of $0.22$, pure rolling gives a cage frequency of $(1-0.22)N/120$ Hz. A localized outer-race defect would be sampled at nine times that rate, or $468$ Hz at $8000$ rpm. Its impulse train is absent from the scalar equation.

To test a self-repair hypothesis one would compare this band and its harmonics under matched load, speed and lubrication, and measure the same surface region before and after treatment. The fitted $c$ quantifies linear modal damping. It cannot identify a change in pit depth or establish material recovery.

\lead{Numerical procedure.} We bracketed sign changes on $0.025\le\rho\le2.4$ with spacing $0.025$ and refined them by Brent's method. An eighth-order Runge--Kutta integrator located the second downward zero of $x'$ including the initial event. We checked the multipliers against the variational equation and repeated the integrations in Li\'enard coordinates. The scan alone cannot exclude tangent or missed roots. All quoted speeds and amplitudes refer to this model.

\appendix
\section{A limitation of the Schwarzian comparison}\label{app:limit}
We show that the estimate $Z(\ell,t)-v\delta L_t(\ell,t)>0$ in Section~4 need not imply $Z(\ell,t)>0$ at a nonstationary peak. Here we keep the peak fixed as the damping strength increases.
\begin{prop}
Assume \eqref{eq:maincase} with $\ell=0$. Keep the polynomial fixed,
put $\psi=\phi/\eps$, and fix $m<t<e$ such that $\psi(t)<\psi(d_1)$.
Then $t\in\mathcal T_0$ for every $\eps>0$, and
\[
 \lim_{\eps\to\infty}\frac{L_t(0,t)}{\eps^2}=-\psi'(t)^2,\qquad
 \lim_{\eps\to\infty}\frac{Z(0,t)}{\eps^4}=-\tfrac12\psi'(t)^4 .
\]
In particular both signs can be strictly negative.
\end{prop}
\begin{proof}
Put $s=t-h$, $r_0=\sqrt{2s}$ and $Q=-\psi'$ on $[d,t]$,
with $p=Q(m)$. Here $0\le Q\le p$.
For $(w,W)=(A,U),(B,V)$ we have
\[
 w_s=1/w+c(s),\qquad W_s=-W/w^2,\qquad
 w\sim r_0,\quad W\sim1/r_0
\]
with $c=-\eps Q(t-s),+\eps Q(t-s)$, respectively.
Both $w$ and $W$ are increasing in the forcing in the weak sense.
Indeed, the difference of two $w$'s solves a linear equation with
coefficient $-1/(w_1 w_2)$ and tends to zero at $s=0$. Integrate from $s=\eta>0$ and let $\eta\downarrow0$. The initial difference is multiplied by a factor at most one.
For ordered $w_1\ge w_2$, the ratio $W_1/W_2$ is nondecreasing from one.
For a constant forcing $\gamma$, define $w$ by
\[
 s=\int_0^w\frac{x}{1+\gamma x}\,\dd x,\qquad 1+\gamma w>0 .
\]
This integral increases from zero to infinity and is asymptotic to $w^2/2$ at zero. Hence $W=w_s=1/w+\gamma$ solves the variation equation with the required normalization. Comparison with $0,\pm\eps p$ therefore gives
\[
 A\le r_0\le B,\qquad U\le r_0^{-1},\qquad
 A^{-1},\,V\le r_0^{-1}+\eps p .
\]
Indeed for the negative constant, $1/w=W+\eps p\le r_0^{-1}+\eps p$,
and for the positive one, $W=\eps p+1/w\le\eps p+r_0^{-1}$.

Both endpoints are transverse, since for $0\le h\le d$
\[
 B(h)\ge\eps(\psi(h)-\psi(t))\ge\eps(\psi(d_1)-\psi(t))>0,
 \quad A(h)\ge A(d)+\eps(\psi(d)-\psi(h)).
\]
In particular $A\ge\eps\psi(d)$ on $[0,d_1]$.
There and on the rest of $[0,d]$ we have $U\le U(d)=O(1)$,
$V\le V(d)=O(\eps)$. Thus for $j=1,2$,
\[
 \int_0^d |k| C_j\,\dd h=O(\eps^j).
\]
Indeed the $B$ term is $O(1)$ after integration, as is the $A$ term
on $[0,d_1]$, since $\int_0^d |k|=O(\eps)$.
On $[d_1,d]$, $(A^{-j})_h\ge j k/A^{j+1}$, so the remaining
integral is at most $U(d)^j/(jA(d)^j)=O(\eps^j)$.

Set $H(h)=\int_h^t Q(\tau)\,\dd\tau$. Integrating $B_s$ and using
$B\ge r_0$ gives $\eps H\le B\le\eps H+r_0$.
For each fixed $h\in[d,t)$,
\[
 B(h)/\eps\longrightarrow H(h),\qquad V(h)/\eps\longrightarrow Q(t).
\]
To prove the second limit, let $0<\delta<t-h$ and denote the minimum
and maximum of $Q$ on $[t-\delta,t]$ by $a_\delta,b_\delta$.
Constant forcing comparison gives
\[
 a_\delta\le V(t-\delta)/\eps
 \le b_\delta+1/(\eps\sqrt{2\delta}).
\]
Moreover,
\[
 0\le\log\frac{V(t-\delta)}{V(h)}
 =\int_h^{t-\delta}\frac{\dd\tau}{B(\tau)^2}
 \le \frac{t-h}{\eps^2H(t-\delta)^2}.
\]
Letting $\eps\to\infty$ and then $\delta\downarrow0$ proves the claim.

Hence $(U+V)/\eps\to Q(t)$ and $J/\eps^3\to H Q(t)^2$
pointwise on $[d,t)$. For $\eps\ge1$ both are bounded by
$C(1+s^{-1/2})$, since $H\le ps$ and
\[
 J/\eps^3\le r_0^{-1}+(ps+r_0)(p+r_0^{-1})^2 .
\]
Apply dominated convergence to \eqref{eq:lt}, \eqref{eq:low}
and \eqref{eq:high}, using the estimate on $[0,d]$.
The limits of $L_t(0,t)/\eps^2$ and $Z(0,t)/\eps^4$ are respectively
\begin{align*}
 -Q(t)\int_d^t Q'\,\dd h&=-Q(t)^2,\\
 -Q(t)^2\left[Q'(d)H(d)+\int_d^t Q''H\,\dd h\right]
 &=-Q(t)^2\int_d^t Q'Q\,\dd h=-Q(t)^4/2 ,
\end{align*}
where $H'=-Q$, $H(t)=0$ and $Q(d)=0$.

For an explicit example take
\[
 \ell=0,\qquad P(z)=7(z-1/100)(z-1/4)(z-1),\qquad
 \psi(h)=\sqrt z\,R(z),\qquad z=2h,
\]
where $R(z)=z^3-441z^2/250+49z/80-7/400$.
Then $d_1=1/200$, $d=1/8$, $e=1/2$.
As $R(1/4)=41/1000$, condition \eqref{eq:maincase} holds.
Also $R(1/100)>-7/400$, $R(3/4)=-257/2000$, and
$(2zP'-P)(3/4)=7\cdot73/400>0$. Hence
\[
 m<3/8<e,\qquad
 \psi(3/8)=-257\sqrt3/4000<\psi(d_1).
\]

Thus $t=3/8$ gives the claimed signs for all sufficiently large $\eps$.
\end{proof}

\section*{Formal verification and reproducibility}
Theorem~\ref{th:main} has been formalized in Lean~4. The declaration \texttt{Septic.main\_theorem} in \texttt{Attainment.lean} proves both upper bounds with multiplicity and their attainment at every prescribed $\eps>0$. The formal proof identifies the first return to the positive $y$-axis and compares the orders of its displacement zeros with those of $D_0$. For sharpness it uses the corrected energy in Section~5. The formalization does not cover the full positive-base statement of Theorem~\ref{th:all}, the quadratic fit, the strong-damping calculation or the numerical experiments. The \href{https://github.com/kunfengphd/odd-septic-lienard}{companion materials} give the source files, dependency versions and instructions for replaying the proofs.

\section*{Author contributions and use of AI tools}
Kun Feng formulated the mathematical problem from questions about self-excited vibration in rotating machinery. The author identified the limit-cycle count for this family as a special case of the second part of Hilbert's sixteenth problem. The author set the research direction, proposed approaches to the proof and guided the use of AI tools throughout the investigation. The author also supplied the engineering context and posed the questions in Section~\ref{sec:apps}.

AI tools assisted with the derivations, the search for counterexamples, the preparation and checking of code, and the drafting of the manuscript.

\clearpage
\raggedright

\end{document}